\documentclass[a4paper]{amsart}

\usepackage{amssymb,stmaryrd}
\usepackage{mathrsfs}
\usepackage[dvipsnames]{xcolor}
\usepackage[inline]{enumitem}
\usepackage{tikz}
	\usetikzlibrary{positioning}
\usepackage{tikz-cd}
\usepackage[hidelinks]{hyperref}
\usepackage{cleveref}

\numberwithin{equation}{section}

\newcommand{\st}{:}

\DeclareMathOperator{\Hom}{Hom}
\newcommand{\conv}{\mathsf{conv}\,}

\newcommand{\sgn}{\mathsf{sign}\,}
\newcommand{\sign}[1]{\mathsf{sign}(#1)}

\newtheorem{theorem}{Theorem}[section]
\newtheorem{lemma}[theorem]{Lemma}
\newtheorem{proposition}[theorem]{Proposition}
\newtheorem{corollary}[theorem]{Corollary}
\newtheorem{innercustomthm}{Theorem}
\newenvironment{customthm}[1]
  {\renewcommand\theinnercustomthm{#1}\innercustomthm}
  {\endinnercustomthm}

\theoremstyle{definition}
\newtheorem{definition}[theorem]{Definition}
\newtheorem{construction}[theorem]{Construction}
\newtheorem{example}[theorem]{Example}

\theoremstyle{remark}
\newtheorem{remark}[theorem]{Remark}

\title{Cluster-tilted polytopes}
\author{Nicholas J. Williams}
\urladdr{https://nchlswllms.github.io/}
\email{nw480@cam.ac.uk}
\address{Department of Pure Mathematics and Mathematical Statistics, Centre for Mathematical Sciences, University of Cambridge, Wilberforce Rd, Cambridge, CB3 0WB,~UK}

\thanks{I~am currently supported by EPSRC grant EP/W001780/1.}

\begin{document}

\begin{abstract}
Given a triangulation $T$ of a convex polygon, we construct a three-dimensional polytope whose triangulations are in bijection with equivalence classes of maximal green sequences of the quiver of~$T$.
This proves two conjectures from the previous paper of the author ``Oriented matroids from type $\mathbb{A}$ cluster categories'', namely that the oriented matroids constructed in that paper are realisable, and that all of their triangulations are stackable.
The construction of the polytopes uses the combinatorics of binary trees, cross-ratios, and Segre determinants, whilst the proof of stackability uses the theory of taut triangulations of three-manifolds.
\end{abstract}

\maketitle

\section{Introduction}

Maximal green sequences arose nearly simultaneously in the mathematics and physics literature.
In mathematics, they were introduced by Keller \cite{kel-green} in the context of cluster algebras, where they are sequences of ``forwards'' mutations from the initial seed of a cluster algebra to its maximal seed.
Keller gave a combinatorial rule for colouring the vertices of the associated quiver green or red.
Mutating at a green vertex is forwards mutation, which then turns this vertex red.
A maximal green sequence is a sequence of forwards mutations that turns the quiver from all green to all red.

In physics, maximal green sequences were introduced by Cecotti, Cordova, and Vafa \cite{ccv} in the context of 4d $\mathcal{N} = 2$ supersymmetric gauge theories, where the BPS spectrum is described by a maximal green sequence (if there are finitely many BPS states).
This is related to the connection between maximal green sequences, quantum dilogarithm identities \cite{reineke_poisson}, and the Kontsevich--Soibelman wall-crossing formula in Donaldson--Thomas theory \cite{ks_stability}: one can construct a tuple of quantum dilogarithms from a maximal green sequence, and the wall-crossing formula guarantees that the product of this tuple is independent of the choice of maximal green sequence.

In the representation theory of finite-dimensional algebras, maximal green sequences have various incarnations \cite{njw-mg}: as finite maximal chains of torsion classes \cite{nagao,bst_green}, sequences of mutations of $2$-term silting objects \cite{bst}, and maximal backwards $\Hom$-orthogonal sequences of bricks \cite{igusa_mgs,treffinger,dem-kel}.
In terms of Bridgeland stability conditions on abelian categories \cite{bridgeland}, they arise from chambers with finitely many stable objects.
These are, of course, all just different ways of looking at the same thing.

Maximal green sequences, or rather their equivalence classes \cite{njw-mg}, correspond to triangulations of three-manifolds.
This idea has existed longer in the physics literature than the mathematics literature, and can be found in various forms, along with related ideas and constructions, in the papers \cite{nrt,ds,gt,ty_n2tca,ccv,ty_3d3d,nty}.
In particular, it was shown in \cite{njw-hst} that equivalence classes of maximal green sequences of the linearly oriented $A_{n}$ quiver were in bijection with triangulations of a three-dimensional cyclic polytope with $n + 3$ vertices.
This bijection is such that exchange pairs of the maximal green sequence are in bijection with $3$-simplices of the triangulation; equivalence of maximal green sequences is precisely equality of exchange pairs.

A natural question is whether, for \textit{any} orientation $Q$ of the $A_{n}$ Dynkin diagram, there is a polytope whose triangulations are in bijection with equivalence classes of maximal green sequences of~$Q$.
One can broaden this question further.
Orientations of the $A_{n}$ Dynkin diagram are a subset of the quivers reachable from linearly oriented $A_{n}$ by mutation: the quivers $Q_{T}$ constructed from triangulations $T$ of an $(n + 3)$-gon.
One can ask whether, for any triangulation $T$ of a convex $(n + 3)$-gon, there is a polytope $P_{T}$ whose triangulations are in bijection with equivalence classes of maximal green sequences of~$Q_{T}$.

A partial answer to this question was given in the paper \cite{njw-mat}: one can always construct an oriented matroid $\mathcal{M}_{T}$ such that equivalence classes of maximal green sequences of $Q_{T}$ are in bijection with ``stackable'' triangulations of~$\mathcal{M}_{T}$.
However, this left open two questions.
\begin{enumerate}
\item Are the oriented matroids $\mathcal{M}_{T}$ realisable as polytopes over~$\mathbb{R}$?

\item Is every triangulation of~$\mathcal{M}_{T}$ stackable?
\end{enumerate}
In this paper, we resolve both of these questions in the affirmative.

\begin{customthm}{A}[{\Cref{thm:realisation} and~\Cref{thm:stackable}, \Cref{cor:mgs}}]\label{thm:intro}
Let $T$ be a triangulation of a convex $(n + 3)$-gon and let $\mathcal{M}_{T}$ be the associated oriented matroid.
\begin{enumerate}
\item $\mathcal{M}_{T}$ is realisable as a polytope $P_{T}$ in~$\mathbb{R}^{3}$.\label{op:intro:realisation}

\item All triangulations of $P_{T}$ are stackable.\label{op:intro:stackable}

\item Hence, there is a bijection between triangulations of $P_{T}$ and equivalence classes of maximal green sequences of~$Q_{T}$.
\end{enumerate}
\end{customthm}

The proofs of the different parts of \Cref{thm:intro}, found by generative AI, are beautiful and instructive.
For \Cref{thm:intro}\eqref{op:intro:realisation}, we have that the oriented matroid $\mathcal{M}_{T}$ from \cite{njw-mat} is encoded neatly by the dual tree of the two-dimensional triangulation $T$: the sign associated to a four-element basis depends on the four-leaved subtree determined by the basis elements.
Using the four-point condition on binary trees from \cite{buneman}, one can associate polynomials in a variable $\varepsilon$ to the leaves of the tree, such that, as $\varepsilon$ tends to zero, the cross-ratios tend to zero or one according to the sign of the ordered basis.
This allows one to construct matrices realising the oriented matroids using the Segre determinants of \cite{pratt}.
The resulting polytopes $P_{T}$ have vertices on the quadric given by the image of the Segre embedding of $\mathbb{RP}^{1} \times \mathbb{RP}^{1}$ in $\mathbb{RP}^{3}$ and, following this, can be viewed as convex ideal polyhedra in three-dimensional anti-de Sitter space \cite{dms}.
We call the polytopes $P_{T}$ ``cluster-tilted polytopes'' in reference to \cite{bmr}, because, as in \cite{njw-mat}, the oriented matroids $\mathcal{M}_{T}$ result from (basic) cluster-tilting objects in the $A_{n}$ cluster category, which correspond to triangulations of a convex $(n + 3)$-gon.

For \Cref{thm:intro}\eqref{op:intro:stackable}, the key observation is that all triangulations of $P_{T}$ have a ``taut'' structure in the sense of \cite{lackenby}.
Stackability of the triangulations then follows from general results on the topology of taut triangulations \cite{ss}.
Taut triangulations are very natural from the cluster perspective, since the taut structure reflects the fact that a $3$-simplex encodes a flip of two-dimensional triangulations.
Implicit links between taut triangulations and cluster theory already existed in the literature by combining either of the papers \cite{nty} or \cite{kano} with \cite{agol}.

This paper is structured as follows.
In \Cref{sect:back}, we give background on oriented matroids and in particular those constructed in \cite{njw-mat}.
In \Cref{sect:realisation}, we prove that these oriented matroids are realisable, and in \Cref{sect:stackability}, we prove that all of their triangulations are stackable.

\subsection*{AI statement}

The construction of the matrix $M(\varepsilon)$ was found by ChatGPT-5.6 Sol~Pro.
The idea to prove that all of the triangulations of $P_{T}$ are stackable using \cite{ss} was also found by ChatGPT-5.6 Sol~Pro.
It was subsequently pointed out by ChatGPT-6.2 Astra Extra High that \cite[Theorem~3.2]{ss} does not apply directly to our setting, since this paper assumes that the boundary components of the three-manifolds are Klein bottles or tori.
The author verified that the proof of \cite[Theorem~3.2]{ss} does go through in our situation as well.
The author also used ChatGPT-5.6 Sol~Pro to attempt to find the sources in the literature of the ideas used in the arguments found by~AI.
ChatGPT-6.2 Astra Extra High was used for proofreading.
Generative AI was not used to produce any of the text (or figures) in the paper itself.
The calculations in \Cref{ex:polytope} were carried out by hand and using SageMath~9.5.

\section{Background}\label{sect:back}

In \cite{njw-mat}, a rank-four oriented matroid was constructed from a triangulation of a convex polygon.
The purpose of this paper is to realise these matroids and show that all of their triangulations are stackable.
As with unoriented matroids, oriented matroids can be specified in several different cryptomorphic ways.
We identify oriented matroids with chirotopes, but find it convenient to keep them linguistically separate, so that we talk of an oriented matroid $\mathcal{M}$ having a chirotope~$\chi$.

\begin{definition}[{\cite[Definition~3.5.3]{blswz}}]\label{def:chiro}
Let $r \geqslant 1$ be an integer, and let $E$ be a finite set, known as the \emph{ground set}.
A \emph{chirotope} of \emph{rank} $r$ on $E$ is a map $\chi \colon E^r \to \{-1, 0, +1\}$ which satisfies the following three properties.
\begin{enumerate}
\item $\chi$ is not identically zero.
\item $\chi$ is alternating, that is, \[
\chi(x_{\pi(1)}, x_{\pi(2)}, \dots, x_{\pi(r)}) = \sign{\pi}\chi(x_{1}, x_{2}, \dots, x_{r})
\] for all $x_{1}, x_{2}, \dots, x_{r} \in E$ and every permutation $\pi$ of $[r] := \{1, 2, \dots, r\}$.\label{op:chiro:alt}
\item For all $x_{1}, x_{2}, \dots, x_{r}, y_{1}, y_{2}, \dots, y_{r} \in E$ such that \[
\chi(y_{i}, x_{2}, x_{3}, \dots, x_{r}) \chi(y_{1}, y_{2}, \dots, y_{i - 1}, x_{1}, y_{i + 1}, y_{i + 2}, \dots, y_{r}) \geqslant 0
\]
for all $i \in [r]$, we have that \[
\chi(x_{1}, x_{2}, \dots, x_{r}) \chi(y_{1}, y_{2}, \dots, y_{r}) \geqslant 0.
\]
\end{enumerate}

The chirotope $\chi$ is \emph{realisable} (over $\mathbb{R}$) if there exists a map $\rho \colon E \to \mathbb{R}^r$ such that \[
\chi(x_{1}, x_{2}, \dots, x_{r}) = \sgn \det (\rho(x_{1}) \rho(x_{2}) \dots \rho(x_{r})),
\] 
where here we have specified a matrix by its column vectors.

A \emph{basis} of $\chi$ is a subset $B = \{b_{1}, \dots, b_{r}\} \subseteq E$ such that $\chi(b_{1}, \dots, b_{r}) \neq 0$.
\end{definition}

We now recall the definition of the oriented matroids from \cite{njw-mat}.
For this, we need the following notions.

\begin{definition}
We call a permutation in the subgroup of the symmetric group $\mathfrak{S}_{m}$ generated by the permutation $x \mapsto x + 1 \mod m$ a \emph{cyclic} permutation.
Given a subset $\{a_{1}, a_{2}, \dots, a_{l}\} \subseteq [m]$ with $l \geqslant 3$, we write $a_{1} \prec a_{2} \prec \dots \prec a_{l}$ if there is a cyclic permutation $\pi \in \mathfrak{S}_{m}$ such that $\pi(a_{1}) < \pi(a_{2}) < \dots < \pi(a_{l})$ in the usual ordering on $[m]$.
We call the ordering $a_{1} \prec a_{2} \prec \dots \prec a_{l}$ a \emph{cyclic ordering}. 
We use the symbol $\preccurlyeq$ with the obvious meaning: either the elements each side of $\preccurlyeq$ are equal, or the cyclic ordering holds.
\end{definition}

Let $T$ be a triangulation of a convex $m$-gon, where $m \geqslant 4$.
We label the vertices of the $m$-gon anti-clockwise by the elements of $[m]$.
We construct an oriented matroid $\mathcal{M}_{T}$ from $T$ by specifying its chirotope.
Given $x, y \in [m]$ with $x \neq y$, we denote the arc with vertices $x$ and $y$ by $xy$.
We refer to a subset of $[m]$ of size $k$ as a \emph{$k$-subset}.

\begin{definition}[{\cite[Definition~3.1]{njw-mat}}]\label{def:mt}
The ground set of the oriented matroid $\mathcal{M}_{T}$ is $[m]$.
Let $\{a, b, c, d\}$ be a 4-subset of~$[m]$ such that $a \prec b \prec c \prec d$.
We then define the chirotope $\chi_{T}$ of $\mathcal{M}_{T}$ to be \[
\chi_{T}(a, b, c, d) := \left\{
	\begin{array}{ll}
	+1 & \text{ if there is an arc } xy \text{ of } T \text{ with } a \prec b \preccurlyeq x \prec c \prec d \preccurlyeq y, \\
	-1 & \text{ if there is an arc } xy \text{ of } T \text{ with } a \preccurlyeq x \prec b \prec c \preccurlyeq y \prec d.
	\end{array}
 \right.
\]
We extend this to tuples which are not cyclically ordered by requiring that $\chi_{T}$ be alternating, in the sense of Definition~\ref{def:chiro}\eqref{op:chiro:alt}.
\end{definition}

Definition~\ref{def:mt} originates from an extriangulated structure on the cluster category corresponding to the $m$-gon; see \cite[Lemma~4.1]{njw-mat}.

\section{Realising the oriented matroids}\label{sect:realisation}

\begin{figure}
\[
\begin{tikzpicture}[scale=1.25]

\coordinate (6) at (120:2);
\coordinate (1) at (180:2);
\coordinate (2) at (240:2);
\coordinate (3) at (300:2);
\coordinate (4) at (0:2);
\coordinate (5) at (60:2);

\draw (1) -- (2) -- (3) -- (4) -- (5) -- (6) -- (1);
\draw (1) -- (3);
\draw (3) -- (5);
\draw (5) -- (1);

\coordinate (l6) at (90:2.25);
\coordinate (l1) at (150:2.25);
\coordinate (l2) at (210:2.25);
\coordinate (l3) at (270:2.25);
\coordinate (l4) at (330:2.25);
\coordinate (l5) at (30:2.25);

\coordinate (123) at (240:1.4);
\coordinate (561) at (120:1.4);
\coordinate (345) at (0:1.4);
\coordinate (135) at (0:0);

\draw[blue] (l2) -- (123);
\draw[blue] (l3) -- (123);
\draw[blue] (l4) -- (345);
\draw[blue] (l5) -- (345);
\draw[blue] (l6) -- (561);
\draw[blue] (l1) -- (561);
\draw[blue] (135) -- (561);
\draw[blue] (135) -- (345);
\draw[blue] (135) -- (123);

\node at (l6) {\color{blue} $\bullet$};
\node at (l1) {\color{blue} $\bullet$};
\node at (l2) {\color{blue} $\bullet$};
\node at (l3) {\color{blue} $\bullet$};
\node at (l4) {\color{blue} $\bullet$};
\node at (l5) {\color{blue} $\bullet$};

\node at (123) {\color{blue} $\bullet$};
\node at (561) {\color{blue} $\bullet$};
\node at (345) {\color{blue} $\bullet$};
\node at (135) {\color{blue} $\bullet$};

\node at (120:2.25) {$6$};
\node at (180:2.25) {$1$};
\node at (240:2.25) {$2$};
\node at (300:2.25) {$3$};
\node at (0:2.25) {$4$};
\node at (60:2.25) {$5$};

\node at (90:2.6) {\color{blue} $l_{6}$};
\node at (150:2.6) {\color{blue} $l_{1}$};
\node at (210:2.6) {\color{blue} $l_{2}$};
\node at (270:2.6) {\color{blue} $l_{3}$};
\node at (330:2.6) {\color{blue} $l_{4}$};
\node at (30:2.6) {\color{blue} $l_{5}$};

\end{tikzpicture}
\]
\caption{The dual graph of a triangulation}\label{fig:dual_graph}
\end{figure}
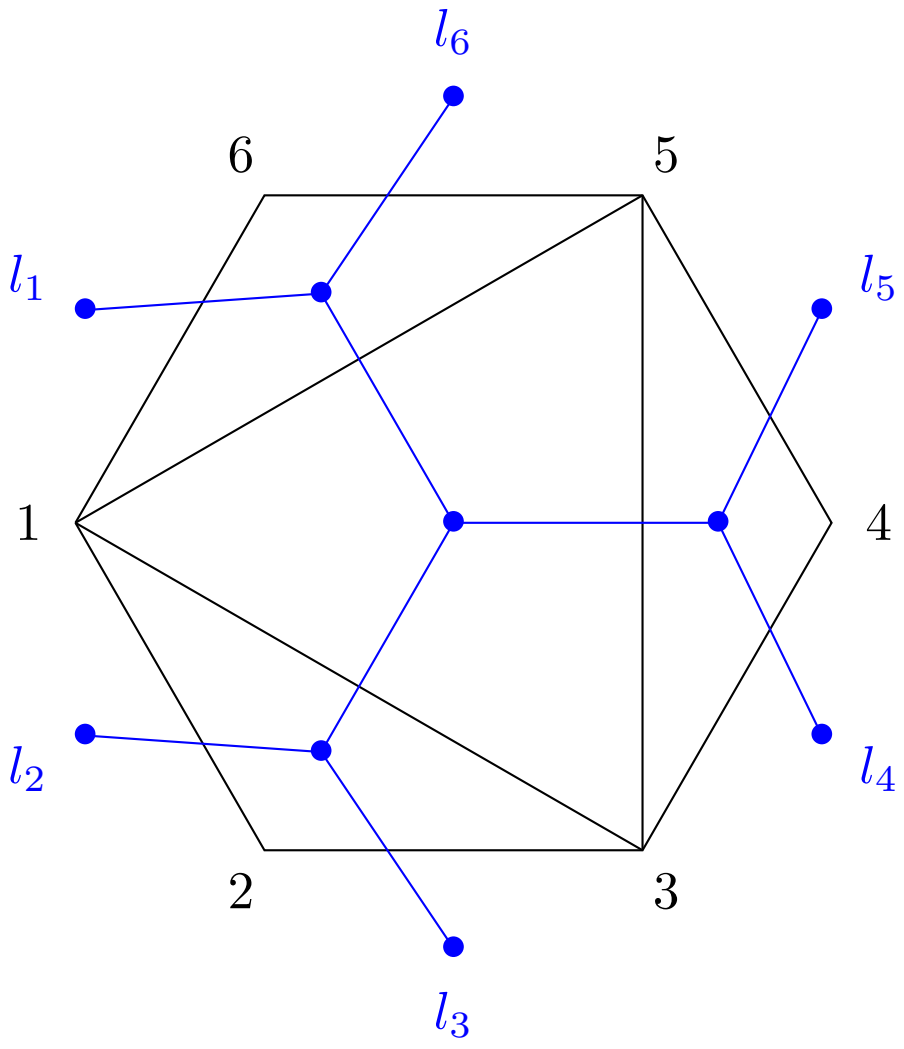

The polytopes which realise the oriented matroids $\mathcal{M}_{T}$ are constructed using the combinatorics of the dual graph of $T$ to define their vertices in~$\mathbb{R}^{3}$.

\begin{definition}
Given a triangulation $T$ of a convex $m$-gon, define the \emph{dual graph} $G(T)$ as follows.
\begin{enumerate}
\item The vertices $G_{0}(T)$ are given by the triangles of $T$ and the edges of the $m$-gon.

\item The edges $G_{1}(T)$ join triangles which share a common arc, and join boundary edges to the triangles which contain them.
\end{enumerate}
The dual graph $G(T)$ is a tree.
The \emph{leaves} of $G(T)$, meaning vertices incident to precisely one edge, are the vertices given by the boundary edges of the $m$-gon.
We label the leaf on the edge $(i - 1)i$ by~$l_i$.
This is illustrated in \Cref{fig:dual_graph}.
\end{definition}

The chirotope $\chi_{T}$ is encoded by four-leaved subtrees of the dual graph~$G(T)$.

\begin{figure}
\[
\begin{tikzpicture}[scale=1.5]

\begin{scope}[shift={(-2.25,0)},scale=0.75]

\coordinate (6) at (120:2);
\coordinate (1) at (180:2);
\coordinate (2) at (240:2);
\coordinate (3) at (300:2);
\coordinate (4) at (0:2);
\coordinate (5) at (60:2);

\draw (1) -- (2) -- (3) -- (4) -- (5) -- (6) -- (1);
\draw (1) -- (3);
\draw (3) -- (5);
\draw (5) -- (1);

\coordinate (l6) at (90:2.25);
\coordinate (l1) at (150:2.25);
\coordinate (l2) at (210:2.25);
\coordinate (l3) at (270:2.25);
\coordinate (l4) at (330:2.25);
\coordinate (l5) at (30:2.25);

\coordinate (123) at (240:1.4);
\coordinate (561) at (120:1.4);
\coordinate (345) at (0:1.4);
\coordinate (135) at (0:0);

\draw[red,very thick] (l2) -- (123);
\draw[red,very thick] (l3) -- (123);
\draw[blue] (l4) -- (345);
\draw[red,very thick] (l5) -- (345);
\draw[red,very thick] (l6) -- (561);
\draw[blue] (l1) -- (561);
\draw[red,very thick] (135) -- (561);
\draw[red,very thick] (135) -- (345);
\draw[red,very thick] (135) -- (123);

\node at (l6) {\color{red} $\bullet$};
\node at (l1) {\color{blue} $\bullet$};
\node at (l2) {\color{red} $\bullet$};
\node at (l3) {\color{red} $\bullet$};
\node at (l4) {\color{blue} $\bullet$};
\node at (l5) {\color{red} $\bullet$};

\node at (123) {\color{red} $\bullet$};
\node at (561) {\color{red} $\bullet$};
\node at (345) {\color{red} $\bullet$};
\node at (135) {\color{red} $\bullet$};

\node at (120:2.25) {$6$};
\node at (180:2.25) {$1$};
\node at (240:2.25) {$2$};
\node at (300:2.25) {$3$};
\node at (0:2.25) {$4$};
\node at (60:2.25) {$5$};

\node at (90:2.6) {\color{red} $l_{6}$};
\node at (150:2.6) {\color{blue} $l_{1}$};
\node at (210:2.6) {\color{red} $l_{2}$};
\node at (270:2.6) {\color{red} $l_{3}$};
\node at (330:2.6) {\color{blue} $l_{4}$};
\node at (30:2.6) {\color{red} $l_{5}$};

\node at (270:3.25) {$G(T)|_{2356} = 23 \mid 56$};

\end{scope}

\begin{scope}[shift={(2.25,0)},scale=0.75]

\coordinate (6) at (120:2);
\coordinate (1) at (180:2);
\coordinate (2) at (240:2);
\coordinate (3) at (300:2);
\coordinate (4) at (0:2);
\coordinate (5) at (60:2);

\draw (1) -- (2) -- (3) -- (4) -- (5) -- (6) -- (1);
\draw (1) -- (3);
\draw (3) -- (5);
\draw (5) -- (1);

\coordinate (l6) at (90:2.25);
\coordinate (l1) at (150:2.25);
\coordinate (l2) at (210:2.25);
\coordinate (l3) at (270:2.25);
\coordinate (l4) at (330:2.25);
\coordinate (l5) at (30:2.25);

\coordinate (123) at (240:1.4);
\coordinate (561) at (120:1.4);
\coordinate (345) at (0:1.4);
\coordinate (135) at (0:0);

\draw[red,very thick] (l2) -- (123);
\draw[red,very thick] (l3) -- (123);
\draw[blue] (l4) -- (345);
\draw[blue] (l5) -- (345);
\draw[red,very thick] (l6) -- (561);
\draw[red,very thick] (l1) -- (561);
\draw[red,very thick] (135) -- (561);
\draw[blue] (135) -- (345);
\draw[red,very thick] (135) -- (123);

\node at (l6) {\color{red} $\bullet$};
\node at (l1) {\color{red} $\bullet$};
\node at (l2) {\color{red} $\bullet$};
\node at (l3) {\color{red} $\bullet$};
\node at (l4) {\color{blue} $\bullet$};
\node at (l5) {\color{blue} $\bullet$};

\node at (123) {\color{red} $\bullet$};
\node at (561) {\color{red} $\bullet$};
\node at (345) {\color{blue} $\bullet$};
\node at (135) {\color{red} $\bullet$};

\node at (120:2.25) {$6$};
\node at (180:2.25) {$1$};
\node at (240:2.25) {$2$};
\node at (300:2.25) {$3$};
\node at (0:2.25) {$4$};
\node at (60:2.25) {$5$};

\node at (90:2.6) {\color{red} $l_{6}$};
\node at (150:2.6) {\color{red} $l_{1}$};
\node at (210:2.6) {\color{red} $l_{2}$};
\node at (270:2.6) {\color{red} $l_{3}$};
\node at (330:2.6) {\color{blue} $l_{4}$};
\node at (30:2.6) {\color{blue} $l_{5}$};

\node at (270:3.25) {$G(T)|_{1236} = 61 \mid 23$};

\end{scope}

\end{tikzpicture}
\]
\caption{Four-leaved subtrees and separation}\label{fig:separation}
\end{figure}
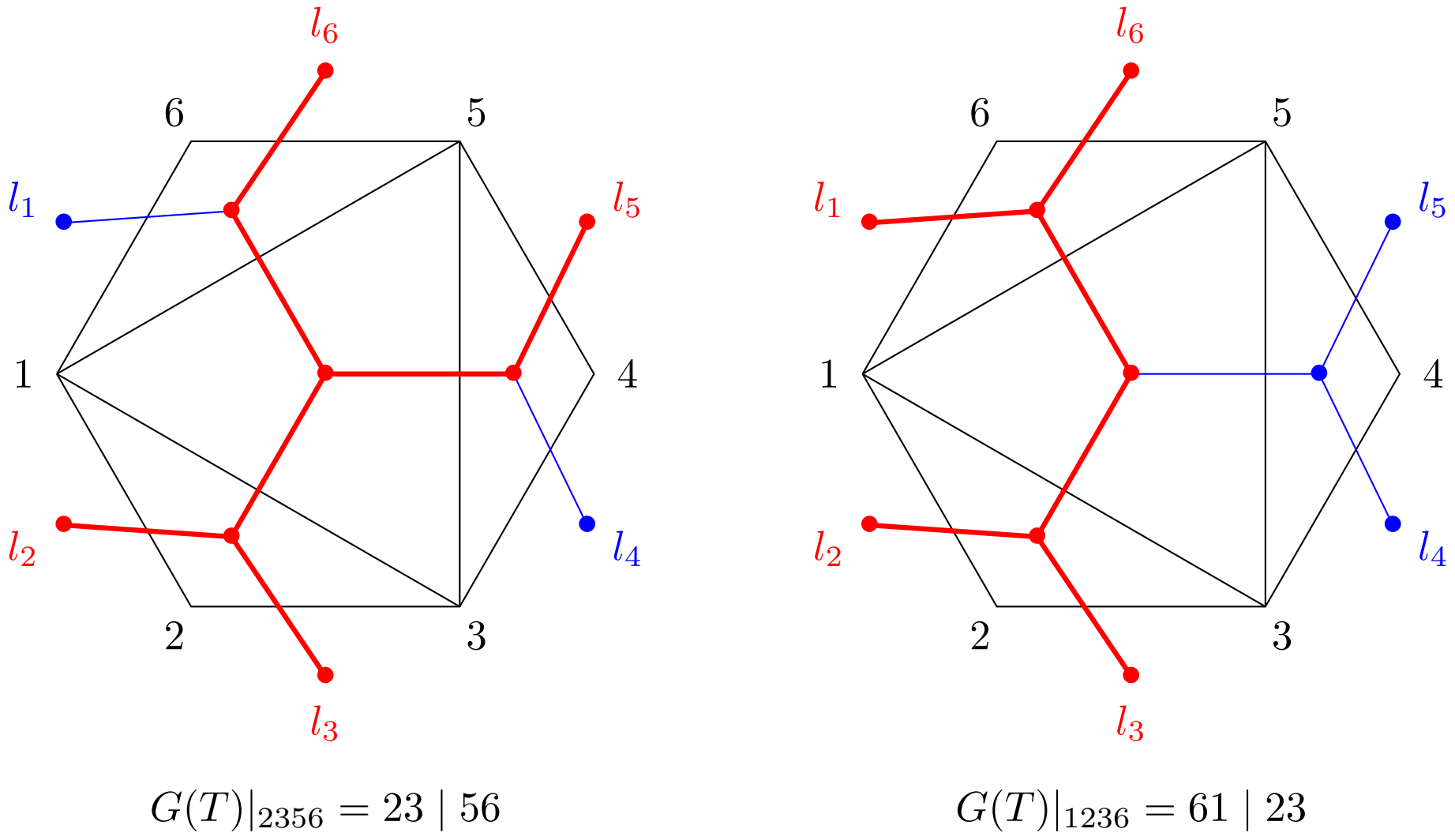

\begin{definition}
Given the dual graph $G(T)$ and distinct leaves $l_a, l_b, l_c, l_d$, there is a unique minimal four-leaved subtree of $G(T)$ with leaves $l_a, l_b, l_c, l_d$, which we denote $G(T)|_{abcd}$.
We write $G(T)|_{abcd} = ab \mid cd$ if $G(T)|_{abcd}$ \emph{separates} $l_a$ and $l_b$ from $l_c$ and $l_d$, meaning that there are disjoint paths in $G(T)|_{abcd}$ connecting $l_a$ and $l_b$ with each other and $l_c$ and $l_d$ with each other, respectively.
This is illustrated in \Cref{fig:separation}.
\end{definition}

\begin{lemma}\label{lem:chi_tree}
For $a \prec b \prec c \prec d$, we have \[
\chi_{T}(a, b, c, d) = \left\{
	\begin{array}{ll}
	+1 & \text{if } G(T)|_{abcd} = ab \mid cd, \\
	-1 & \text{if } G(T)|_{abcd} = da \mid bc. \\
	\end{array}
\right.
\]
\end{lemma}
\begin{proof}
Suppose that $\chi_{T}(a, b, c, d) = +1$, so that there is an arc $xy$ of $T$ such that \[
a \prec b \preccurlyeq x \prec c \prec d \preccurlyeq y.
\]
This implies that the arc $xy$ divides the $m$-gon into two polygons, one of which contains $l_a$ and $l_{b}$, and the other of which contains $l_{c}$ and $l_{d}$.
It is then easy to see that $G(T)|_{abcd} = ab \mid cd$.

Conversely, suppose that $G(T)|_{abcd} = ab \mid cd$.
Then choose an edge $e$ of $G(T)|_{abcd}$ which lies on the path between the two valency-three vertices of $G(T)|_{abcd}$.
Removing $e$ from $G(T)$ divides it into two trees, one of which contains $l_{a}$ and $l_{b}$ and the other of which contains $l_{c}$ and $l_{d}$.
Therefore, $e$ is given by an arc $xy$ of $T$ dividing the $m$-gon into a polygon containing $l_{a}$ and $l_{b}$ and a polygon containing $l_{c}$ and $l_{d}$.
Up to swapping $x$ and $y$, this implies that \[
a \prec b \preccurlyeq x \prec c \prec d \preccurlyeq y,
\]
and so $\chi_{T}(a, b, c, d) = +1$.

The case where $\chi_{T}(a, b, c, d) = -1$ follows just as this case does, as this means $\chi_{T}(d, a, b, c) = +1$.
\end{proof}

We will use the structure of the dual graph to define a matrix realising the oriented matroid $\mathcal{M}_{T}$.
The above lemma shows how $\mathcal{M}_{T}$ is encoded in the dual graph.

\begin{definition}
We root the dual graph $G(T)$ at the leaf $l_m$ and order the remaining leaves with the usual total order $l_1 < l_2 < \dots < l_{m - 1}$.
At every internal vertex, we call its two outgoing subtrees \emph{left} and \emph{right} according to this order.
Given an internal vertex $v \in G_{0}(T)$, we define $\mathsf{depth}(v)$ such that if $v$ is the internal vertex adjacent to the root $l_{m}$, then $\mathsf{depth}(v) = 0$, and otherwise $\mathsf{depth}(v) = \mathsf{depth}(w) + 1$, where $w$ is the next vertex on the path from $v$ to $l_{m}$.

For $i \in [m - 1]$, define $R_{i}$ to be the set of internal vertices $v$ on the path from $l_{i}$ to $l_{m}$ such that $l_{i}$ lies in the right subtree of~$v$.
Hence, $R_{1} = \varnothing$ and $R_{m - 1}$ consists of all of the internal vertices on the path from $l_{m - 1}$ to~$l_{m}$.
We then define \[
z_{i}(\varepsilon) = \sum_{v \in R_{i}} \varepsilon^{\mathsf{depth}(v)}.
\] 
\end{definition}

\begin{figure}
\[
\begin{tikzpicture}[scale=1.5]

\coordinate (6) at (120:2);
\coordinate (1) at (180:2);
\coordinate (2) at (240:2);
\coordinate (3) at (300:2);
\coordinate (4) at (0:2);
\coordinate (5) at (60:2);

\draw (1) -- (2) -- (3) -- (4) -- (5) -- (6) -- (1);
\draw (1) -- (3);
\draw (3) -- (5);
\draw (5) -- (1);

\coordinate (l6) at (90:2.25);
\coordinate (l1) at (150:2.25);
\coordinate (l2) at (210:2.25);
\coordinate (l3) at (270:2.25);
\coordinate (l4) at (330:2.25);
\coordinate (l5) at (30:2.25);

\coordinate (123) at (240:1.4);
\coordinate (561) at (120:1.4);
\coordinate (345) at (0:1.4);
\coordinate (135) at (0:0);

\draw[blue] (l2) -- (123);
\draw[blue] (l3) -- (123);
\draw[blue] (l4) -- (345);
\draw[blue] (l5) -- (345);
\draw[blue] (l6) -- (561);
\draw[blue] (l1) -- (561);
\draw[blue] (135) -- (561);
\draw[blue] (135) -- (345);
\draw[blue] (135) -- (123);

\node at (l6) {\color{OliveGreen} $\blacksquare$};
\node at (l1) {\color{blue} $\bullet$};
\node at (l2) {\color{blue} $\bullet$};
\node at (l3) {\color{blue} $\bullet$};
\node at (l4) {\color{blue} $\bullet$};
\node at (l5) {\color{blue} $\bullet$};

\node at (123) {\color{blue} $\bullet$};
\node at (561) {\color{blue} $\bullet$};
\node at (345) {\color{blue} $\bullet$};
\node at (135) {\color{blue} $\bullet$};

\node at (120:2.25) {$6$};
\node at (180:2.25) {$1$};
\node at (240:2.25) {$2$};
\node at (300:2.25) {$3$};
\node at (0:2.25) {$4$};
\node at (60:2.25) {$5$};


\node at (110:1.3) {\color{OliveGreen} 0};
\node at (60:0.2) {\color{OliveGreen} 1};
\node at (10:1.3) {\color{OliveGreen} 2};
\node at (250:1.3) {\color{OliveGreen} 2};


\node at (155:3) {\color{blue} $z_{1}(\varepsilon) = 0$};
\node at (205:3) {\color{blue} $z_{2}(\varepsilon) = 1$};
\node at (270:2.65) {\color{blue} $z_{3}(\varepsilon) = \varepsilon^{2} + 1$};
\node at (330:3) {\color{blue} $z_{4}(\varepsilon) = \varepsilon + 1$};
\node at (30:3) {\color{blue} $z_{5}(\varepsilon) = \varepsilon^{2} + \varepsilon + 1$};

\end{tikzpicture}
\]
\caption{The values of $z_{i}(\varepsilon)$ for $T_{\Delta}$}\label{fig:z_i-values}
\end{figure}
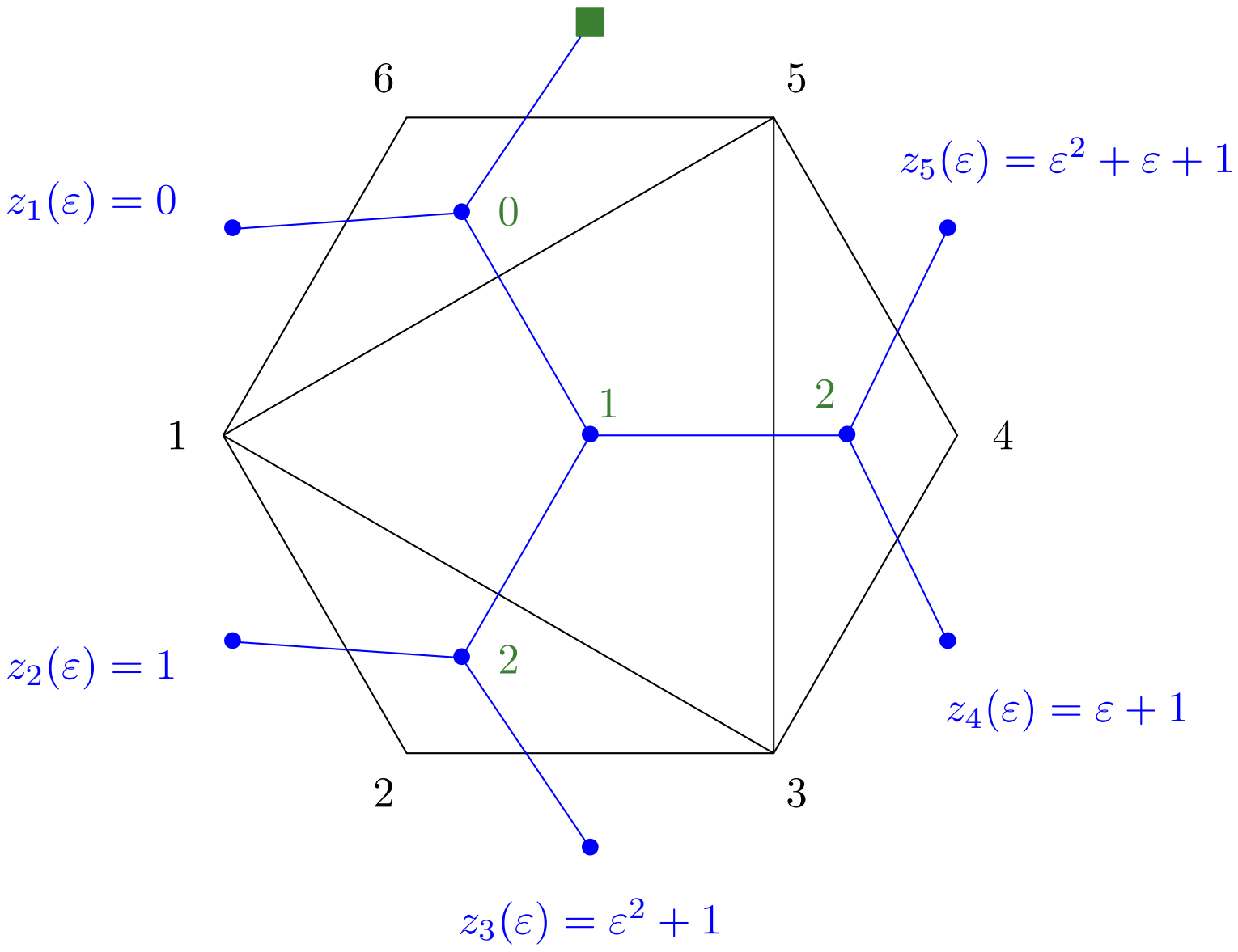

\begin{example}
We compute $z_{i}(\varepsilon)$ for the triangulation $T_{\Delta}$ shown in \Cref{fig:z_i-values}.
The internal vertices of $G(T_{\Delta})$ are labelled by their depth.
\end{example}

\begin{lemma}\label{lem:ordering}
For sufficiently small $\varepsilon > 0$, we have \[
z_{1}(\varepsilon) < z_{2}(\varepsilon) < \dots < z_{m - 1}(\varepsilon).
\]
\end{lemma}
\begin{proof}
Choose $i, j \in [m - 1]$ with $i < j$.
Let $v_{ij}$ be the least common ancestor of $l_i$ and $l_{j}$ in the tree $G(T)$ and let $\lambda_{ij} := \mathsf{depth}(v_{ij})$.
Then the path from $l_{i}$ to $l_{m}$ goes into the left subtree of~$v_{ij}$, whereas the path from $l_{j}$ to $l_{m}$ goes into the right subtree of $v_{ij}$, and the paths are the same from $v_{ij}$ to~$l_{m}$.
Hence, \[
z_{j}(\varepsilon) - z_{i}(\varepsilon) = \varepsilon^{\lambda_{ij}}(1 + O(\varepsilon)).
\]
The $O(\varepsilon)$ term may be negative, but for sufficiently small $\varepsilon > 0$, the term will have absolute value less than one, giving that $z_{j}(\varepsilon) > z_{i}(\varepsilon)$.
\end{proof}

Later it will be useful to write the determinants of the matrix realising $\chi_{T}$ using cross-ratios.

\begin{definition}
For $a < b < c < d < m$, denote the cross-ratio \[
q_{abcd}(\varepsilon) := \frac{(z_{b}(\varepsilon) - z_{a}(\varepsilon))(z_{d}(\varepsilon) - z_{c}(\varepsilon))}{(z_{c}(\varepsilon) - z_{a}(\varepsilon))(z_{d}(\varepsilon) - z_{b}(\varepsilon))}.
\]
We set $z_{m}(\varepsilon)$ to be the point at infinity, and so cross-ratios involving this point are \[
q_{abcm}(\varepsilon) := \frac{(z_{b}(\varepsilon) - z_{a}(\varepsilon))}{(z_{c}(\varepsilon) - z_{a}(\varepsilon))}.
\]
\end{definition}

How these cross-ratios behave in the $\varepsilon \to 0$ limit is determined by the combinatorics of four-leaved subtrees of $G(T)$.

\begin{lemma}\label{lem:zero_limit}
For $a < b < c < d$, we have that \[
\text{As } \varepsilon \to 0, \quad \left\{
	\begin{array}{ll}
	\text{if } G(T)|_{abcd} = ab \mid cd, & q_{abcd}(\varepsilon) \to 0, \\
	\text{if } G(T)|_{abcd} = da \mid bc, & q_{abcd}(\varepsilon) \to 1. 
	\end{array}
 \right.
\]
\end{lemma}

In order to prove this lemma, we will need to use that the integers $\lambda_{ij}$ satisfy the usual four-point relation from \cite{buneman}, as is straightforward to show.

\begin{lemma}\label{lem:4point}
For $a, b, c, d \in [m - 1]$ with $a < b < c < d$, if $G(T)|_{abcd} = ab \mid cd$, then \[
\lambda_{ab} + \lambda_{cd} > \lambda_{ac} + \lambda_{bd} = \lambda_{ad} + \lambda_{bc},
\]
and if $G(T)|_{abcd} = da \mid bc$, then \[
\lambda_{ad} + \lambda_{bc} > \lambda_{ab} + \lambda_{cd} = \lambda_{ac} + \lambda_{bd}.
\]
\end{lemma}

This four-point relation is a tropicalisation of the three-term Pl\"ucker relations; see \cite{ss_tg} for more details.

\begin{proof}[{Proof of \Cref{lem:zero_limit}}]
We consider the $G(T)|_{abcd} = ab \mid cd$ case first.
If $d = m$, then, as in the proof of \Cref{lem:ordering}, the lowest exponent of $\varepsilon$ in the numerator of $q_{abcm}$ is $\lambda_{ab}$, whilst the lowest exponent in the denominator is $\lambda_{ac}$.
Then $G(T)|_{abcd} = ab \mid cd$ guarantees that $\lambda_{ab} > \lambda_{ac}$, so $q_{abcd}(\varepsilon) \to 0$ in this case.

Hence, we may assume that $a, b, c, d \in [m - 1]$.
Similarly, the lowest exponent of $\varepsilon$ in the numerator of $q_{abcd}(\varepsilon)$ is $\lambda_{ab} + \lambda_{cd}$, whilst the lowest exponent in the denominator is $\lambda_{ac} + \lambda_{bd}$.
\Cref{lem:4point} gives us that $\lambda_{ab} + \lambda_{cd} > \lambda_{ac} + \lambda_{bd}$ when $G(T)|_{abcd} = ab \mid cd$, so we have that $q_{abcd}(\varepsilon) \to 0$ in this case.

For the $G(T)|_{abcd} = da \mid bc$ case, it suffices to note that \[
1 - q_{abcd}(\varepsilon) = \frac{(z_{d}(\varepsilon) - z_{a}(\varepsilon))(z_{c}(\varepsilon) - z_{b}(\varepsilon))}{(z_{c}(\varepsilon) - z_{a}(\varepsilon))(z_{d}(\varepsilon) - z_{b}(\varepsilon))} \quad \text{and} \quad 1 - q_{abcm}(\varepsilon) = \frac{(z_{c}(\varepsilon) - z_{b}(\varepsilon))}{(z_{c}(\varepsilon) - z_{a}(\varepsilon))},
\]
and apply the same logic again.
Indeed, using the second relation from \Cref{lem:4point} shows that the first fraction tends to zero as $\varepsilon \to 0$, and for the second fraction we have that $\lambda_{bc} > \lambda_{ac}$.
\end{proof}

We can now construct the desired matrix and prove that it realises the oriented matroid~$\chi_{T}$.

\begin{construction}
We transform the $z_{i}(\varepsilon)$ using the M\"obius transformation $z \mapsto \frac{z}{1 + z}$ to obtain \[
w_{i}(\varepsilon) := \frac{z_{i}(\varepsilon)}{1 + z_{i}(\varepsilon)} \quad \text{for } i < m, \qquad w_{m}(\varepsilon) := 1.
\]
Then, define the $4 \times m$ matrix $M(\varepsilon)$ to have columns \[
M_{i}(\varepsilon) :=
\begin{pmatrix}
1 \\
i \\
w_{i}(\varepsilon) \\
iw_{i}(\varepsilon)
\end{pmatrix}.
\]
Given $\{a, b, c, d\} \subseteq [m]$ with $a < b < c < d$, we denote by $M_{abcd}(\varepsilon)$ the $4 \times 4$ submatrix of $M(\varepsilon)$ with these column indices.
\end{construction}

\begin{theorem}\label{thm:realisation}
There exists $\hat{\varepsilon} > 0$ such that for every $a < b < c < d$, \[
\sgn \det M_{abcd}(\hat{\varepsilon}) = \chi_{T}(a, b, c, d).
\]
\end{theorem}
\begin{proof}
In the sense of Pratt \cite{pratt}, the matrix $M(\varepsilon)$ is a Segre matrix, since its columns are of the form \[
M_{i}(\varepsilon) = 
\begin{pmatrix}
1 \\
w_{i}(\varepsilon)
\end{pmatrix}
\otimes
\begin{pmatrix}
1 \\
i
\end{pmatrix}
\] and the determinant $\det M_{abcd}(\varepsilon)$ is a Segre determinant.
The explicit formula from \cite[Example~1.1]{pratt} makes $\det M_{abcd}(\varepsilon)$ easy to calculate, namely we have
\begin{align*}
\det M_{abcd}(\varepsilon) &= (b - a)(d - c)(w_{c}(\varepsilon) - w_{a}(\varepsilon))(w_{d}(\varepsilon) - w_{b}(\varepsilon)) \\
 &\quad- (c - a)(d - b)(w_{b}(\varepsilon) - w_{a}(\varepsilon))(w_{d}(\varepsilon) - w_{c}(\varepsilon)).
\end{align*}
We can now rewrite this using cross-ratios.
It is a standard fact that cross-ratios are invariant under M\"obius transformations \cite[Theorem~8.5]{h_fpg}.
Thus, we have \[
\frac{(w_{b}(\varepsilon) - w_{a}(\varepsilon))(w_{d}(\varepsilon) - w_{c}(\varepsilon))}{(w_{c}(\varepsilon) - w_{a}(\varepsilon))(w_{d}(\varepsilon) - w_{b}(\varepsilon))} = q_{abcd}(\varepsilon),
\]
and so we can write 
\begin{equation}\label{eq:det}
\det M_{abcd}(\varepsilon) = (c - a)(d - b)(w_{c}(\varepsilon) - w_{a}(\varepsilon))(w_{d}(\varepsilon) - w_{b}(\varepsilon))(r_{abcd} - q_{abcd}(\varepsilon)),
\end{equation}
where \[
r_{abcd} := \frac{(b - a)(d - c)}{(c - a)(d - b)}.
\]
Note that $r_{abcd} \in (0, 1)$, as $\frac{b - a}{c - a}, \frac{d - c}{d - b} \in (0, 1)$.

Every factor of \eqref{eq:det} apart from the final one is positive for sufficiently small $\varepsilon$ by \Cref{lem:ordering}, as $0 \leqslant z_{i}(\varepsilon) < z_{j}(\varepsilon)$ implies $w_{i}(\varepsilon) < w_{j}(\varepsilon)$.
Consequently, we have that \[\sgn \det M_{abcd}(\varepsilon) = \sgn (r_{abcd} - q_{abcd}(\varepsilon)).\]
Hence, we just need to show that we can choose $\varepsilon$ such that this expression always has the right sign.
Let \[
\eta = \min_{a < b < c < d} \min \{r_{abcd}, 1 - r_{abcd}\} > 0.
\]
By \Cref{lem:zero_limit}, one can choose $\varepsilon = \hat{\varepsilon} > 0$ such that for all $a < b < c < d$
\begin{itemize}
\item if $G(T)|_{abcd} = ab \mid cd$, then $q_{abcd}(\hat{\varepsilon}) < \eta \leqslant r_{abcd}$, and

\item if $G(T)|_{abcd} = da \mid bc$, then $1 - q_{abcd}(\hat{\varepsilon}) < \eta \leqslant 1 - r_{abcd}$, which gives $q_{abcd(\hat{\varepsilon})} > r_{abcd}$.
\end{itemize}
Hence, $\sgn \det M_{abcd}(\hat{\varepsilon}) = \chi_{T}(a, b, c, d)$ by \Cref{lem:chi_tree}.
\end{proof}

We can thus define the following polytope realising the oriented matroid~$\mathcal{M}_{T}$.

\begin{definition}
Given a triangulation $T$ of the $m$-gon, define the polytope $P_{T}$ as \[
P_{T} := \conv \{(i, w_{i}(\hat{\varepsilon}), iw_{i}(\hat{\varepsilon})) \st i \in [m]\},
\]
where $\conv$ indicates the convex hull.
\end{definition}

Note that the vertices of $P_{T}$ are indeed the points $(i, w_{i}(\hat{\varepsilon}), iw_{i}(\hat{\varepsilon}))$: none of these points lies in the interior of $P_{T}$, since none of the signed circuits of the oriented matroid $\mathcal{M}_{T}$ has one half as a singleton; see \cite[Proposition~3.9, Remark~3.11]{njw-mat}.

\begin{example}\label{ex:polytope}
We continue the worked example of the construction of the polytope $P_{T_{\Delta}}$.
We compute the values of $q_{abcd}(\varepsilon)$ for all $abcd \in \binom{[6]}{4}$ in \Cref{table:cross-ratios}.
In this table, we also show that for $\hat{\varepsilon} = \frac{1}{10}$, we have that $q_{abcd}(\hat{\varepsilon}) < r_{abcd}$ for $\chi_{T_{\Delta}}(a, b, c, d) = +1$ and $q_{abcd}(\hat{\varepsilon}) > r_{abcd}$ for $\chi_{T_{\Delta}}(a, b, c, d) = -1$.
We then have
\begin{align*}
z_{1}\Bigl(\frac{1}{10}\Bigr) &= 0\, , & z_{2}\Bigl(\frac{1}{10}\Bigr) &= 1\, , & z_{3}\Bigl(\frac{1}{10}\Bigr) &= \frac{101}{100}\, , \\
z_{4}\Bigl(\frac{1}{10}\Bigr) &= \frac{11}{10}\, , & z_{5}\Bigl(\frac{1}{10}\Bigr) &= \frac{111}{100}\, .
\end{align*}
Hence,
\begin{align*}
w_{1}\Bigl(\frac{1}{10}\Bigr) &= 0\, , & w_{2}\Bigl(\frac{1}{10}\Bigr) &= \frac{1}{2}\, , & w_{3}\Bigl(\frac{1}{10}\Bigr) &= \frac{101}{201}\, , \\
w_{4}\Bigl(\frac{1}{10}\Bigr) &= \frac{11}{21}\, , & w_{5}\Bigl(\frac{1}{10}\Bigr) &= \frac{111}{211}\, , & w_{6}\Bigl(\frac{1}{10}\Bigr) &= 1.
\end{align*}
We therefore have \renewcommand{\arraystretch}{1.2} \[
M\Bigl(\frac{1}{10}\Bigr) = 
\begin{pmatrix}
1 & 1 & 1 & 1 & 1 & 1 \\
1 & 2 & 3 & 4 & 5 & 6 \\
0 & \frac{1}{2} & \frac{101}{201} & \frac{11}{21} & \frac{111}{211} & 1 \\
0 & 1 & \frac{303}{201} & \frac{44}{21} & \frac{555}{211} & 6
\end{pmatrix}.\renewcommand{\arraystretch}{1}
\]
\Cref{table:cross-ratios} displays the minors of $M\bigl(\frac{1}{10}\bigr)$, and one can verify that for all $abcd \in \binom{[6]}{4}$, we have $\sgn \det M_{abcd}\bigl(\frac{1}{10}\bigr) = \chi_{T_{\Delta}}(a, b, c, d)$.
\end{example}

\begin{table}
\renewcommand{\arraystretch}{1.5}
\[
\begin{tabular}{c|c|c|c|c|c}
$abcd$ & $\chi_{T}(a, b, c, d)$ & $q_{abcd}(\varepsilon)$ & $r_{abcd}$ & $q_{abcd}(1/10)$ & $\det M_{abcd}\bigl(\frac{1}{10}\bigr)$ \\
\hline
$1234$ & $-1$ & $\frac{\varepsilon - \varepsilon^2}{(\varepsilon^{3} + \varepsilon)}$ & $\frac{1}{4}$ & $\frac{90}{101}$ & $-\frac{37}{1206}$ \\
$1235$ & $-1$ & $\frac{\varepsilon}{(\varepsilon^{2} + 1)(\varepsilon^{2} + \varepsilon)}$ & $\frac{1}{3}$ & $\frac{1000}{1111}$ & $-\frac{1889}{42411}$ \\
$1236$ & $-1$ & $\frac{1}{\varepsilon^{2} + 1}$ & $\frac{3}{8}$ & $\frac{100}{101}$ & $-\frac{497}{402}$ \\
$1245$ & $+1$ & $\frac{\varepsilon^{2}}{(\varepsilon + 1)(\varepsilon^{2} + \varepsilon)}$ & $\frac{1}{9}$ & $\frac{10}{121}$ & $\frac{31}{8862}$ \\
$1246$ & $-1$ & $\frac{1}{\varepsilon + 1}$ & $\frac{1}{6}$ & $\frac{10}{11}$ & $-\frac{7}{3}$ \\
$1256$ & $-1$ & $\frac{1}{\varepsilon^{2} + \varepsilon + 1}$ & $\frac{1}{16}$ & $\frac{100}{111}$ & $-\frac{1489}{422}$ \\
$1345$ & $+1$ & $\frac{(\varepsilon^{2} + 1)\varepsilon^{2}}{(\varepsilon + 1)\varepsilon}$ & $\frac{1}{3}$ & $\frac{101}{1100}$ & $\frac{15940}{890631}$ \\
$1346$ & $-1$ & $\frac{\varepsilon^{2} + 1}{\varepsilon + 1}$ & $\frac{4}{9}$ & $\frac{101}{110}$ & $-\frac{10}{9}$ \\
$1356$ & $-1$ & $\frac{\varepsilon^{2} + 1}{\varepsilon^{2} + \varepsilon + 1}$ & $\frac{1}{6}$ & $\frac{101}{111}$ & $-\frac{33000}{14137}$ \\
$1456$ & $-1$ & $\frac{\varepsilon + 1}{\varepsilon^{2} + \varepsilon + 1}$ & $\frac{3}{8}$ & $\frac{110}{111}$ & $-\frac{5470}{4431}$ \\
$2345$ & $+1$ & $\varepsilon^{2}$ & $\frac{1}{4}$ & $\frac{1}{100}$ & $\frac{160}{296877}$ \\
$2346$ & $+1$ & $\frac{\varepsilon^{2}}{\varepsilon}$ & $\frac{1}{3}$ & $\frac{1}{10}$ & $\frac{10}{603}$ \\
$2356$ & $+1$ & $\frac{\varepsilon^{2}}{\varepsilon^{2} + \varepsilon}$ & $\frac{1}{9}$ & $\frac{1}{11}$ & $\frac{100}{42411}$ \\
$2456$ & $-1$ & $\frac{\varepsilon}{\varepsilon^{2} + \varepsilon}$ & $\frac{1}{3}$ & $\frac{10}{11}$ & $-\frac{190}{4431}$ \\
$3456$ & $-1$ & $\frac{\varepsilon - \varepsilon^{2}}{\varepsilon}$ & $\frac{1}{4}$ & $\frac{9}{10}$ & $-\frac{26000}{890631}$
\end{tabular}
\]
\caption{The cross-ratios for constructing $P_{T_{\Delta}}$}\label{table:cross-ratios}
\renewcommand{\arraystretch}{1}
\end{table}

\begin{remark}\label{rmk:ads}
The polytopes $P_{T}$ we construct are nice examples of polytopes inscribed in quadrics, as studied in the paper \cite{dms}.
Indeed, one can view $P_{T}$ as living in an affine chart of $\mathbb{RP}^{3}$, where it has vertices living on the quadric $x_{0}x_{3} - x_{1}x_{2} = 0$, which is the image of the Segre embedding $\mathbb{RP}^{1} \times \mathbb{RP}^{1} \hookrightarrow \mathbb{RP}^{3}$.
As in \cite{dms}, $P_{T}$ can therefore be seen as an ideal polyhedron in three-dimensional anti-de Sitter space: the closure of the projective model for three-dimensional anti-de Sitter space is a solid torus bounded by the image of the Segre embedding.
The upper facets of $P_{T}$ are the future-directed facets and the lower facets are the past-directed facets (under the appropriate time orientation).

Moreover, $P_{T}$ is a \textit{convex} ideal polyhedron in three-dimensional anti-de Sitter space by \cite[Proposition~2.7]{dms}, since the projections onto the $\mathbb{RP}^{1}$ factors of the Segre embedding give the points $\left(\begin{smallmatrix}
1 \\
i
\end{smallmatrix}\right)$
and $\left(\begin{smallmatrix}	
1 \\
w_{i}(\hat{\varepsilon})
\end{smallmatrix}\right)$,
which are arranged in the same cyclic order on the circle~$\mathbb{RP}^{1}$, by \Cref{lem:ordering}.

Call the \emph{equator} of $P_{T}$ the union of the edges which are the intersection of an upper facet and a lower facet.
The equator is then the Hamiltonian cycle of the $1$-skeleton of $P_{T}$ which forms a key part of the criterion for inscription in the main theorem of \cite{dms}.
\end{remark}

\section{Stackability of triangulations}\label{sect:stackability}

We now prove that every triangulation of the polytope $P_{T}$ is stackable; see \Cref{def:graph&stackable} for the definition of stackability.
This proof uses the concept of a taut ideal triangulation of a $3$-manifold from \cite{lackenby}.
Because we need to use technology from the theory of $3$-manifolds, the fact that the matroids $\mathcal{M}_{T}$ are realisable is essential to this proof.

\begin{definition}
A \emph{taut structure} on a $3$-simplex is a choice of transverse orientation on each of its facets such that exactly two of its facets are oriented into the $3$-simplex and exactly two of its facets are oriented outwards.

A $3$-simplex with a taut structure also has a \emph{taut angle pattern}: edges between facets of the same orientation receive the interior angle $\pi$ and edges between facets of different orientation receive the interior angle~$0$.
One can check that precisely two edges of a given $3$-simplex receive interior angle $\pi$, that these edges do not share any vertices, and that the remaining edges receiving interior angle $0$ form a four-cycle in the boundary of the $3$-simplex.
Just as in \Cref{rmk:ads}, we call this four-cycle the \emph{equator} of the simplex.
\end{definition}

\begin{definition}
A \emph{triangulation} $\Delta$ of a $d$-dimensional convex polytope $P$ is a set of $d$-simplices such that the following hold.
\begin{enumerate}
\item For all $\sigma \in \Delta$, the vertices of $\sigma$ are vertices of~$P$.

\item For all $\sigma, \tau \in \Delta$, $|\sigma| \cap |\tau|$ is either empty or a common face of both $\sigma$ and~$\tau$.

\item $\bigcup_{\sigma \in \Delta} |\sigma| = P$.
\end{enumerate}
Here our convention is that each simplex $\sigma \in \Delta$ is identified with its vertex set, and $|\sigma|$ is its geometric realisation given by the convex hull of its vertices.
For $0 \leqslant k \leqslant d$, by the set of \emph{$k$-simplices} of $\Delta$, we mean the set of $k$-dimensional faces of the $d$-simplices of~$\Delta$.
In other words, we treat $\Delta$ as a simplicial complex, but identify $\Delta$ with the set of maximal simplices of this simplicial complex.

A \emph{taut} triangulation of a $3$-dimensional polytope $P$ is a triangulation of $P$ together with a choice of taut structure for each $3$-simplex of the triangulation such that
\begin{enumerate}
\item each $2$-simplex of the triangulation receives the same transverse orientation from the $3$-simplices it is a face of, and

\item each internal $1$-simplex of the triangulation receives interior angle $\pi$ from precisely two $3$-simplices.
\end{enumerate}
Here an \emph{internal} $1$-simplex is one not contained in the facets of~$P$.
\end{definition}

\begin{remark}
In \cite{ss}, a taut triangulation need only involve an assignment of taut angle patterns; a taut triangulation with transverse orientations of $2$-simplices is called a ``transverse'' taut triangulation.
\end{remark}

We will show that all triangulations of the polytope $P_{T}$ are taut, and then use results on taut triangulations to show that they are also stackable.
In order to do this, recall the following notions.

\begin{definition}[{\cite[Definition~3.15]{njw-mat}}]
Let $\sigma = \{a, b, c, d\} \subseteq [m]$ with $a \prec b \prec c \prec d$.
By $\sigma$ we represent the simplex in $P_{T}$ with the corresponding vertices.
If $\chi_{T}(a, b, c, d) = +1$, then we say that $\{a, b, d\}$ and $\{b, c, d\}$ are the \emph{upper facets} of~$\sigma$, and $\{a, b, c\}$ and $\{a, c, d\}$ are the \emph{lower facets} of~$\sigma$.
If $\chi_{T}(a, b, c, d) = -1$, then $\chi_{T}(d, a, b, c) = + 1$, so the same definition applies in this case too.
\end{definition}

Hence, every simplex $\sigma$ in $P_{T}$ has a canonical orientation on each of its facets: the upper facets are oriented outwards and the lower facets are oriented inwards.
This then induces a taut angle pattern on $\sigma$.
Let the \emph{upper edge} of $\sigma$ be the edge which is the intersection of its upper facets, and define the \emph{lower edge} similarly.
Then the taut angle pattern on $\sigma$ assigns $\pi$ to the upper and lower edges, and $0$ to equatorial edges.

\cite[Lemma~3.16]{njw-mat} shows that if $\sigma$ and $\tau$ are simplices of a triangulation $\Delta$ of $P_{T}$ such that $\sigma$ and $\tau$ share a facet, then the shared facet is an upper facet of one of those simplices and a lower facet of the other.
This means that the taut structure on each $3$-simplex of a triangulation of $P_{T}$ given by its upper and lower facets induces the same transverse orientation on each $2$-simplex of the triangulation.
This allows us to define the following oriented graph \cite[Definition~3.17]{njw-mat}.

\begin{definition}\label{def:graph&stackable}
Given a triangulation $\Delta$ of $P_{T}$, define the directed graph $\Gamma_{\Delta}$ which has vertices the $3$-simplices of $\Delta$ and arrows $\sigma \to \tau$ whenever $\sigma \cap \tau$ is an upper facet of $\sigma$ and a lower facet of $\tau$. 
Recall that the triangulation $\Delta$ is called \emph{stackable} if $\Gamma_{\Delta}$ contains no oriented cycles.
\end{definition}

Hence, to prove that all triangulations of $P_{T}$ are taut, the only remaining thing to show is the following proposition.

\begin{proposition}\label{prop:two_3-simplices_pi_incident}
Let $\Delta$ be a triangulation of $P_{T}$ and let $xy$ be an internal $1$-simplex of~$\Delta$.
Then there are precisely two $3$-simplices of $\Delta$ which give $xy$ the interior angle~$\pi$.
\end{proposition}

We prove this proposition by first establishing some lemmas.
Given distinct $x, y \in [m]$, the edge $xy$ divides the remaining vertices into two sets, namely \[
V_{xy} := \{v \in [m] \st x \prec v \prec y\} \quad \text{ and } \quad V_{yx} := \{v \in [m] \st y \prec v \prec x\}.
\]

\begin{lemma}\label{lem:simp_interior_ang}
If $\sigma \in \Delta$ has $xy$ as an edge, then $xy$ has interior angle $\pi$ in $\sigma$ if and only if $\sigma = \{x, p, y, q\}$ where $x \prec p \prec y \prec q$.
\end{lemma}
\begin{proof}
This is immediate from the definition of upper and lower facets.
The upper edge and the lower edge are together precisely the two edges whose vertices are not adjacent in the cyclic ordering.
\end{proof}

\begin{lemma}\label{lem:angle_internal_edge}
Let $xy$ be an internal $1$-simplex of~$\Delta$.
There are at least two $3$-simplices of $\Delta$ which give $xy$ the interior angle $\pi$.
\end{lemma}
\begin{proof}
Recall that the \emph{link} of $xy$ in $\Delta$ is the simplicial subcomplex of $\Delta$ given by \[
\mathrm{link}_{\Delta}(xy) := \{\sigma \setminus \{x, y\} \st \sigma \in \Delta, \, \{x, y\} \subseteq \sigma\}.
\]
Since $\Delta$ consists of $3$-simplices, this link consists of $1$-simplices.
It suffices to show that $\mathrm{link}_{\Delta}(xy)$ contains both vertices in $V_{xy}$ and vertices in $V_{yx}$.
This is because $\mathrm{link}_{\Delta}(xy)$ is topologically a circle, as $xy$ is an internal $1$-simplex, and so if it contains vertices both in $V_{xy}$ and in $V_{yx}$, it must contain at least two edges $pq$ with one vertex in each of these sets.
Then, by Lemma~\ref{lem:simp_interior_ang}, for each such edge $pq$, $xy$ will receive interior angle $\pi$ in the $3$-simplex $\{x, p, y, q\}$.

Suppose instead for contradiction that $\mathrm{link}_{\Delta}(xy)$ only contains vertices from $V_{xy}$.
Then, let $V = V_{xy} \cup \{x, y\}$.
The simplices \[
\mathrm{star}_{\Delta}(xy) := \bigl\{\sigma \in \Delta \st \{x, y\} \subseteq \sigma\bigr\}
\]
all have vertex sets contained in $V$, by assumption.

Recall the triangulation $T_{V}$ of the polygon with vertex set $V$ constructed in \cite{njw-mat}: this is the triangulation such that $\chi_{T}|_{V} = \chi_{T_{V}}$.
Since $xy$ is a boundary edge of the polygon with vertices~$V$, we have that it is a boundary edge of the convex hull $\conv V$ by applying \cite[Proposition~3.13]{njw-mat} to the chirotope $\chi_{T_{V}}$.
Hence, $xy$ is also a boundary edge of the union of simplices $\mathrm{star}_{\Delta}(xy)$, as they are contained in~$\conv V$.
However, this is a contradiction, since $xy$ was assumed to be an internal $1$-simplex of~$\Delta$, and so it must be an internal $1$-simplex of $\mathrm{star}_{\Delta}(xy)$.
\end{proof}

We call edges of $P_{T}$ lying in the equator \emph{equatorial}.
That is, equatorial edges are those of the form $x(x + 1)$, where $x + 1$ is taken modulo~$m$, as usual.

\begin{lemma}\label{lem:angle_non-eq_edge}
Let $xy$ be a boundary edge of $P_{T}$ which is not equatorial.
Then there is at least one simplex of $\Delta$ which gives $xy$ the interior angle~$\pi$.
\end{lemma}
\begin{proof}
We assume that $xy$ belongs to the upper facets of $P_{T}$; the case of the lower facets is similar.
Then $xy$ is an internal arc of $T$, and so has a triangle of $T$ on each of its sides.
This shows that $\mathrm{link}_{\Delta}(xy)$ contains both vertices in $V_{xy}$ and $V_{yx}$.
Since $\mathrm{link}_{\Delta}(xy)$ is connected, there must be a $1$-simplex $pq \in \mathrm{link}_{\Delta}(xy)$ with $p \in V_{xy}$ and $q \in V_{yx}$.
Then, by \Cref{lem:simp_interior_ang}, $\{x, p, y, q\}$ gives $xy$ the interior angle $\pi$.
\end{proof}

\begin{proof}[{Proof of Proposition~\ref{prop:two_3-simplices_pi_incident}}]
Since the Euler characteristic of $P_{T}$ is one, we must have that \[
-\#\Delta + \#\{2\text{-simplices of }\Delta\} - \#\{1\text{-simplices of }\Delta\} + m = 1.
\]
Then 
\begin{align*}
\#\{1\text{-simplices of }\Delta\} &= \#\{\text{Internal }1\text{-simplices of }\Delta\} \\
&\quad + \#\{\text{Non-equatorial boundary }1\text{-simplices of }\Delta\} \\
&\quad + \#\{\text{Equatorial }1\text{-simplices of }\Delta\}.
\end{align*}
Since there are precisely $m$ equatorial $1$-simplices, we therefore have 
\begin{align*}
1 &= -\#\Delta + \#\{2\text{-simplices of }\Delta\} - \#\{\text{Internal }1\text{-simplices of }\Delta\} \\
&\quad - \#\{\text{Non-equatorial boundary }1\text{-simplices of }\Delta\}
\end{align*}
We have that
\begin{align*}
\#\{2\text{-simplices of }\Delta\} &= \# \{\text{Internal }2\text{-simplices}\} + \#\text{Facets} \\
&= 2\#\Delta + (m - 2),
\end{align*}
since every simplex in $\Delta$ has two upper facets, every internal $2$-simplex is the upper facet of a unique $3$-simplex, and there are $m - 2$ lower facets.
This follows from \cite[Proposition~3.13]{njw-mat}, which says that the upper facets are given by triangles of~$T$, and the lower facets are given by triangles $\{a, b, c\}$ such that $\{a - 1, b - 1, c - 1\}$ is a triangle of~$T$.

Hence,
\begin{align*}
1 &= \#\Delta + (m - 2) - \#\{\text{Internal }1\text{-simplices of }\Delta\} \\
&\quad - \#\{\text{Non-equatorial boundary }1\text{-simplices of }\Delta\}.
\end{align*}
The non-equatorial boundary $1$-simplices of $\Delta$ lie either in the upper facets or the lower facets.
There are $(m - 3)$ non-equatorial $1$-simplices in the upper facets and also $(m - 3)$ in the lower facets.
Hence, we have
\begin{equation}\label{eq:euler_char}
\#\Delta = \#\{\text{Internal }1\text{-simplices of }\Delta\} + (m - 3).
\end{equation}

We can also count the simplices in a different way.
Namely, we can send each $3$-simplex of $\Delta$ to the pair of $1$-simplices given by its upper and lower edges.
By \Cref{lem:angle_internal_edge} and \Cref{lem:angle_non-eq_edge}, this gives us that 
\begin{align}\label{eq:edge_inequality}
2\#\Delta &\geqslant 2\#\{\text{Internal }1\text{-simplices of }\Delta\} \\
&\quad + \#\{\text{Non-equatorial boundary }1\text{-simplices of }\Delta\}.\nonumber
\end{align}
The inequality is an equality if and only if all internal $1$-simplices receive interior angle $\pi$ from exactly two $3$-simplices and all non-equatorial boundary $1$-simplices receive interior angle $\pi$ from exactly one $3$-simplex.
(Note that equatorial edges never receive angle~$\pi$.)
However, since the number of non-equatorial boundary $1$-simplices is $2(m - 3)$, as in the previous paragraph, \eqref{eq:euler_char} gives that \eqref{eq:edge_inequality} must be an equality.
Hence, there are exactly two $3$-simplices of $\Delta$ which give $xy$ the interior angle~$\pi$.
\end{proof}

\begin{corollary}
All triangulations $\Delta$ of $P_{T}$ are taut.
\end{corollary}

We will now use tautness to show that for every triangulation $\Delta$ of $P_{T}$, $\Gamma_{\Delta}$ contains no directed cycle, so that $\Delta$ is stackable.
Such directed cycles are related to the following concept from \cite{ss}.

\begin{definition}[{\cite[Definition~2.1]{ss}}]
A smooth embedded loop $\gamma$ in $P_{T}$ is \emph{vertical} with respect to a taut triangulation $\Delta$ if
\begin{enumerate}
\item $\gamma$ lies in the interior of $P_{T}$;

\item $\gamma$ is transverse to the $2$-skeleton of $\Delta$ and does not intersect the $1$-skeleton;

\item for each $3$-simplex $\sigma$ of $\Delta$, we have that every connected component $\alpha$ of $|\sigma| \cap \gamma$ \emph{links} the equator of $\sigma$, meaning that the endpoints of $\alpha$ are separated in $\partial|\sigma|$ by the equator of~$\sigma$. 
\end{enumerate}

\end{definition}

\begin{theorem}\label{thm:stackable}
Every triangulation $\Delta$ of $P_{T}$ is stackable.
\end{theorem}
\begin{proof}
Suppose that the graph $\Gamma_{\Delta}$ contains a directed cycle; without loss of generality we can choose the shortest such cycle.
One can use this directed cycle to construct a loop in $P_{T}$ as follows.
Pick a simplex $\sigma_{0}$ in this directed cycle and a point $x_{0}$ in the interior of $|\sigma_{0}|$.
For the next simplex $\sigma_{0} \to \sigma_{1}$ in the cycle, choose a point $x_{1}$ in the interior of $|\sigma_{1}|$ and choose a smooth embedded path from $x_{0}$ to $x_{1}$ passing through the shared facet of $\sigma_{0}$ and $\sigma_{1}$.
Similarly, choose $x_{2}$ in the interior of $\sigma_{2} \leftarrow \sigma_{1}$ and a path from $x_{1}$ to $x_{2}$ through the shared facet $|\sigma_{1}| \cap |\sigma_{2}|$, ensuring that the path is also smooth at $x_{1}$.
Iterating this process along the whole of the directed cycle $\sigma_{0} \to \sigma_{1} \to \dots \to \sigma_{l} \to \sigma_{0}$, one obtains a loop beginning and ending at~$x_{0}$, which we denote~$\gamma$.
This loop $\gamma$ is vertical, since whenever it passes through a simplex, it enters through a lower facet and exits through an upper facet.
Moreover, $\gamma$ must be embedded, since we chose the shortest directed cycle.
By \cite[Theorem~3.2]{ss}, $\gamma$ must therefore be non-trivial in $\pi_{1}(P_{T})$.
(Note that \cite{ss} works with three-manifolds with boundary components which are either tori or Klein bottles.
Furthermore, \cite{ss} requires that all $1$-simplices of a taut triangulation receive interior angle $\pi$ from precisely two $3$-simplices, whereas we only require this for internal $1$-simplices.
However, the proof of \cite[Theorem~3.2]{ss} carries over to our setting directly.)
This is a contradiction, because $\pi_{1}(P_{T})$ is trivial.
Hence, $\Gamma_{\Delta}$ contains no directed cycle, and so $\Delta$ is stackable.
\end{proof}

Putting together the results of the paper with those of \cite{njw-mat} gives us the following.

\begin{corollary}\label{cor:mgs}
Let $T$ be a triangulation of a convex $(n + 3)$-gon.
Then there is a bijection between triangulations of $P_{T}$ and equivalence classes of maximal green sequences of the quiver $Q_{T}$ of~$T$.
\end{corollary}
\begin{proof}
Triangulations of $P_{T}$ are in bijection with triangulations of $\mathcal{M}_{T}$ by \cite[p. 3]{santos_tom}, as $P_{T}$ is a realisation of $\mathcal{M}_{T}$ by \Cref{thm:realisation}.
Then \cite[Theorem~4.13, Remark~2.7]{njw-mat} gives that there is a bijection between stackable triangulations of $\mathcal{M}_{T}$ and equivalence classes of maximal green sequences of~$Q_{T}$.
Since all triangulations of $P_{T}$, and therefore of $\mathcal{M}_{T}$, are stackable by \Cref{thm:stackable}, we obtain the desired bijection.
\end{proof}

\bibliographystyle{alpha}
\bibliography{/home/njw/Documents/Offline_versions/Jabref/biblio.bib}

\end{document}